\documentclass[11pt]{article}
\usepackage{amsthm,amsmath,amssymb,amsfonts,bm}
\usepackage{mathtools}
\usepackage{geometry}
\usepackage[shortlabels]{enumitem}
\usepackage[english]{babel}
\usepackage[babel]{microtype}
\usepackage[hidelinks]{hyperref}
\usepackage[capitalise]{cleveref}
\usepackage{graphicx}
\usepackage{float}
\usepackage{tikz}
\usetikzlibrary{positioning,arrows.meta,shapes.geometric}
\usetikzlibrary{decorations.pathmorphing}

\newtheorem{theorem}{Theorem}[section]

\newtheorem{lemma}[theorem]{Lemma}
\newtheorem{cor}[theorem]{Corollary}
\newtheorem{claim}[theorem]{Claim}

\theoremstyle{definition}

\newcommand{\ex}{\operatorname{ex}}
\newcommand{\ceil}[1]{\lceil #1\rceil}
\newcommand{\floor}[1]{\lfloor #1\rfloor}

\hypersetup{
  pdftitle={Exact and asymptotic results on clique-saturating non-edges},
  pdfsubject={Extremal graph theory},
  pdfkeywords={saturating non-edge, Turan graph, extremal graph, graph blow-up, tree attachment}
}

\title{Exact and asymptotic results on clique-saturating non-edges}
\author{
Yuzhen Qi\thanks{School of Science, Shandong Jiaotong University, Jinan, China.
Emails: yzq\_sdu\_edu@163.com.}}
\date{}

\begin{document}
\maketitle

\begin{abstract}
For an $H$-free graph $G$, a non-edge is $H$-saturating
if its addition creates a copy of $H$.
Let $f_H(n,m)$ denote the minimum number of
$H$-saturating non-edges over all $n$-vertex
$H$-free graphs with $m$ edges.
For $p\geq3$ and $n\geq2p+1$, we determine
$f_{K_{p+1}}(n,\ex(n,K_{p+1})-d)$ and characterize
all extremal graphs for $0\leq d\leq\floor{n/p}$.
The minimum remains equal to
$\binom n2-\ex(n,K_{p+1})$ for $d<\floor{n/p}$
and decreases by $\ceil{n/p}-1$ at $d=\floor{n/p}$.
Using representations of integers as sums of squares,
we construct, for fixed $p\geq3$, all sufficiently
large $n$, and every integer $m$ satisfying
$\ex(n,K_p)<m\leq\ex(n,K_{p+1})$,
an $n$-vertex $K_{p+1}$-free graph with exactly
$m$ edges whose saturation count is within $O_p(n)$
of the minimum.
Such a graph can be obtained from a blow-up of a graph
depending only on $p$ by deleting $O(\sqrt n)$ edges
for $p=3$, $O(n^{1/4})$ edges for $p=4$, and no edges
for $p\geq5$.
Finally, if $H$ is obtained from $K_{p+1}$ by attaching
trees and taking the disjoint union with a fixed
$(p-1)$-colorable graph, possibly empty, we prove that
$f_{K_{p+1}}(n,m)-f_H(n,m)=O_H(n)$ uniformly over
the same range of $m$.

\medskip
\noindent\textbf{Keywords:} Saturating non-edges; Tur\'an graphs;
extremal graphs; graph blow-ups; tree attachments.

\medskip
\noindent\textbf{AMS Subject Classification:} 05C35, 05C15.
\end{abstract}

\section{Introduction}

All graphs considered are finite and simple, and
subgraphs are not necessarily induced. For a graph $G$, let
$V(G)$, $E(G)$, $e(G)\coloneqq |E(G)|$, and $\chi(G)$ denote its
vertex set, edge set, number of edges, and
\emph{chromatic number}, respectively. For
$X\subseteq V(G)$, let $G[X]$ denote the
\emph{induced subgraph} of $G$ on $X$.
A graph is \emph{$H$-free} if it contains no copy of $H$. The \emph{Tur\'an number} $\ex(n,H)$ is
the maximum number of edges in an $n$-vertex $H$-free
graph.  
For an $H$-free graph $G$, define
\[
\mathcal S_H(G)\coloneqq
\bigl\{xy\in\textstyle\binom{V(G)}{2}\setminus E(G):
                  G+xy\text{ contains a copy of }H\bigr\},
\qquad s_H(G)\coloneqq |\mathcal S_H(G)|,
\]
where $xy$ denotes the unordered pair $\{x,y\}$ and
$G+xy$ denotes the graph obtained from $G$ by adding
the non-edge $xy$. Let
\[
f_H(n,m)\coloneqq \min\{s_H(G): |V(G)|=n,\ e(G)=m,\ G\text{ is }H\text{-free}\},
\]
with the convention $\min\varnothing\coloneqq +\infty$. We write $f_{p+1}$
and $s_{p+1}$ for $f_{K_{p+1}}$ and $s_{K_{p+1}}$, respectively.
The balanced complete $r$-partite graph on $n$ vertices is denoted
by $T_r(n)$, and $t_r(n)\coloneqq e(T_r(n))=\ex(n,K_{r+1})$ by Tur\'an's theorem.

The parameter $f_H(n,m)$ connects the extremal and saturation
problems: instead of requiring every missing edge to create $H$,
it asks how many missing edges have this property at a prescribed
edge count. For $p\ge 3$, every spanning subgraph of $T_{p-1}(n)$
has no $K_{p+1}$-saturating non-edge, so $f_{p+1}(n,m)=0$ for
$0\le m\le t_{p-1}(n)$. Erd\H{o}s and Tuza~\cite{Erdos1990} conjectured that
\[
f_4(n,t_2(n)+1)=\left(\frac{1}{16}+o(1)\right)n^2.
\]
Balogh and Liu~\cite{BL} disproved this conjecture by showing
that $f_4(n,t_2(n)+1)=(2/33+o(1))n^2$. They further conjectured
a generalization of this result to larger cliques, which was
subsequently confirmed by He, Ma, Ma, and Ye~\cite{HMMY}:
for every fixed integer $p\geq 3$,
\[
f_{p+1}(n,t_{p-1}(n)+1)
=\left(\frac{2(p-2)^2}{p(4p^2-11p+8)}+o(1)\right)n^2.
\]
In their concluding remarks, He, Ma, Ma, and Ye~\cite{HMMY}
raised several further questions. They asked for the
determination of $f_{p+1}(n,m)$ throughout the range
\begin{equation}\label{eq:turan-range}
t_{p-1}(n)<m\leq t_p(n).
\end{equation}
They also asked whether, for each admissible value of $m$,
an extremal graph can be obtained from a blow-up of a
prescribed graph by deleting $O(n)$ edges.

Wang, Yang, and Zheng~\cite{WYZ} determined
the asymptotic profile of $f_{p+1}(n,m)$ throughout
\eqref{eq:turan-range} with an additive $O_p(n)$ error.
This leaves open the exact behavior of $f_{p+1}(n,m)$
near the upper Tur\'an threshold. By Tur\'an's theorem,
$f_{p+1}(n,t_p(n))=\binom n2-t_p(n)$.
Our first result determines the smallest edge deficit
$d$ for which $f_{p+1}(n,t_p(n)-d)$ is strictly less
than $f_{p+1}(n,t_p(n))$, and characterizes all
extremal graphs up to and including this deficit.  

\begin{theorem}\label{thm:endpoint}
Let $p\geq 3$ and $n\geq 2p+1$ be integers. Set $q\coloneqq\lfloor n/p\rfloor$, $b\coloneqq\lceil n/p\rceil$,
and $S\coloneqq\binom{n}{2}-t_p(n)$. For every integer $0\leq d\leq q$, we have
\[
f_{p+1}(n,t_p(n)-d)=
\begin{cases}
S, & 0\leq d<q,\\
S-(b-1), & d=q.
\end{cases}
\]
Moreover, for $0\leq d<q$, the extremal graphs are precisely
those obtained from $T_p(n)$ by deleting any $d$ edges.
For $d=q$, the extremal graphs are precisely those obtained
from $T_p(n)$ by one of the following operations:
\begin{enumerate}[label=(\roman*)]
    \item deleting all edges between a vertex in a part
    of size $b$ and a distinct part of size $q$;
    \item deleting a perfect matching between two parts
    of size two, provided that $q=2$ and two such parts exist.
\end{enumerate}
\end{theorem}

Theorem~\ref{thm:endpoint} also yields a corresponding
extremal result for graph coloring
(see Corollary~\ref{cor:timetable}).

The upper-bound construction of Wang, Yang,
and Zheng~\cite{WYZ} obtains near-extremal graphs
with prescribed edge counts by deleting $O_p(n)$
edges from blow-ups.
Our second result reduces the number of edge
deletions to $o(n)$ while retaining an additive
$O_p(n)$ error in the saturation count.
In particular, no edge deletion is needed when
$p\geq5$.

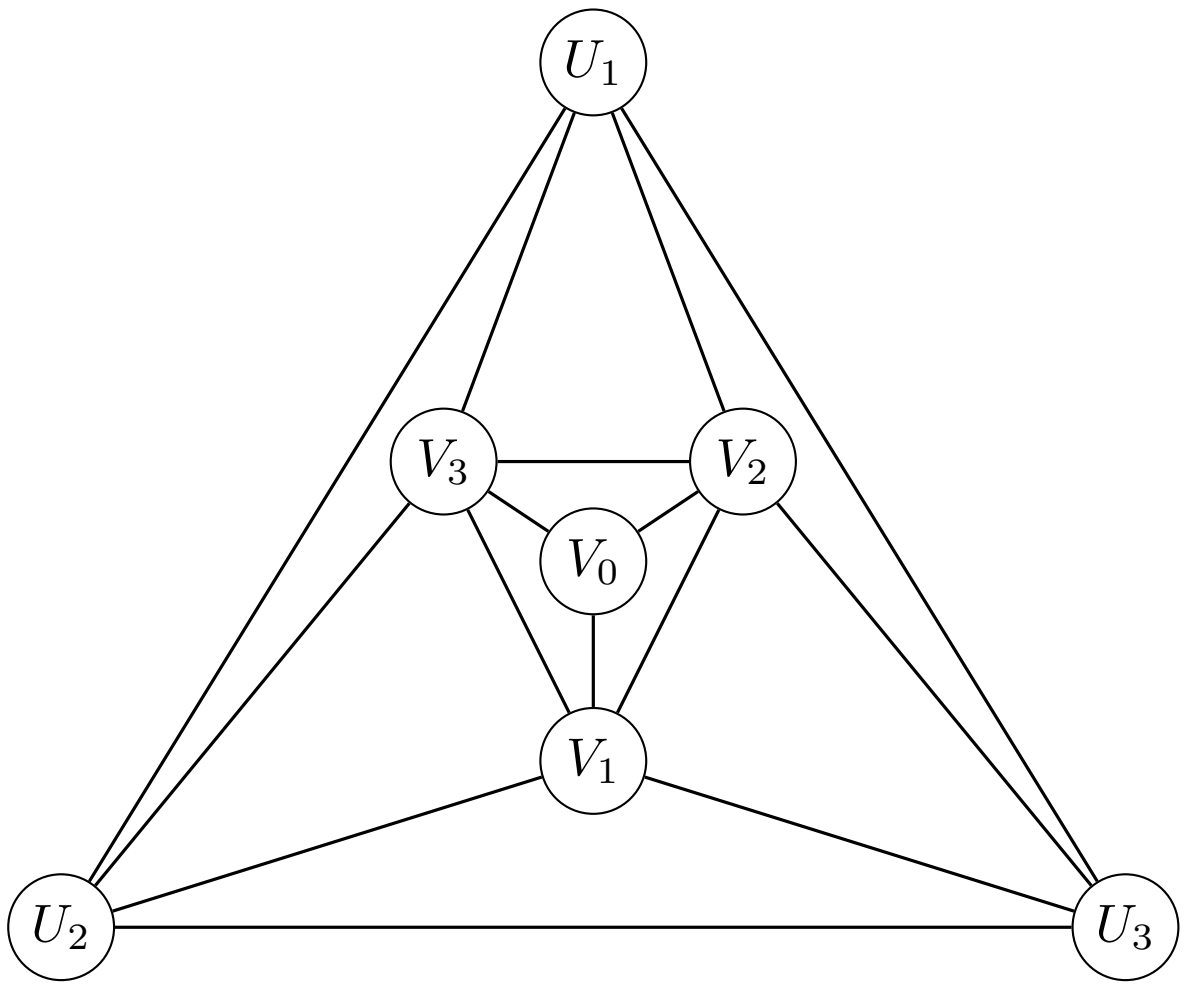
\begin{figure}[H]
    \centering
    \begin{tikzpicture}[
        scale=1.1,
        bvertex/.style={
            circle,
            draw,
            fill=white,
            minimum size=7mm,
            inner sep=0pt,
            font=\small
        },
        bedge/.style={
            line width=0.6pt
        }
    ]

    \node[bvertex] (U1) at (0,3.2) {$U_1$};
    \node[bvertex] (U2) at (-3.2,-2) {$U_2$};
    \node[bvertex] (U3) at (3.2,-2) {$U_3$};

    \node[bvertex] (V1) at (0,-1) {$V_1$};
    \node[bvertex] (V2) at (0.9,0.8) {$V_2$};
    \node[bvertex] (V3) at (-0.9,0.8) {$V_3$};

    \node[bvertex] (V0) at (0,0.2) {$V_0$};

    \draw[bedge] (U1)--(U2);
    \draw[bedge] (U2)--(U3);
    \draw[bedge] (U3)--(U1);

    \draw[bedge] (V1)--(V2);
    \draw[bedge] (V2)--(V3);
    \draw[bedge] (V3)--(V1);

    \draw[bedge] (U1)--(V2);
    \draw[bedge] (U1)--(V3);

    \draw[bedge] (U2)--(V1);
    \draw[bedge] (U2)--(V3);

    \draw[bedge] (U3)--(V1);
    \draw[bedge] (U3)--(V2);

    \draw[bedge] (V0)--(V1);
    \draw[bedge] (V0)--(V2);
    \draw[bedge] (V0)--(V3);

    \end{tikzpicture}
    \caption{The graph $B_4$.}
    \label{fig:B4}
\end{figure}

For $p\geq 3$, let $B_p$ be the graph with vertex set
\[
V(B_p)\coloneqq \{V_0,V_1,\ldots,V_{p-1},U_1,\ldots,U_{p-1}\}
\]
and edge set
\[
E(B_p)\coloneqq
\{V_0V_i:1\leq i\leq p-1\}
\cup
\bigcup_{1\leq i<j\leq p-1}
\{V_iV_j,V_iU_j,U_iV_j,U_iU_j\}.
\]
A \emph{blow-up} of $B_p$ is obtained by replacing its vertices
with pairwise disjoint independent sets, possibly empty, and
joining two such sets by all possible edges if and only if the
corresponding vertices are adjacent in $B_p$. We also use
$V_i$ and $U_i$ to denote the corresponding vertex classes
in a blow-up. The blow-up constructions in~\cite{HMMY,WYZ}
are based on $B_p$.   Figure~\ref{fig:B4} illustrates the case
$p=4$.

\begin{theorem}\label{thm:deletions}
For every fixed integer $p\geq3$, there exists a
constant $C_p>0$ with the following property.
For all sufficiently large $n$ and every integer
$t_{p-1}(n)<m\leq t_p(n)$, there is an $n$-vertex
$K_{p+1}$-free graph $G$ with exactly $m$ edges satisfying
\[
s_{p+1}(G)\leq f_{p+1}(n,m)+C_pn.
\]
Moreover, $G$ can be obtained from a blow-up of $B_p$
by deleting at most
\[
\begin{cases}
C_p n^{1/2} \text{ edges}, & p=3,\\
C_p n^{1/4} \text{ edges}, & p=4,\\
0 \text{ edges}, & p\geq5.
\end{cases}
\]
\end{theorem}

The proof uses representations of integers as sums
of squares to adjust the class sizes of the blow-ups
and thereby reduce the edge surplus.

Our third result concerns the saturation parameter
for general forbidden graphs.
He, Ma, Ma, and Ye~\cite{HMMY} considered the family
of doubly edge-critical graphs.
A graph $H$ is called \emph{doubly edge-critical}
if there exist two distinct edges $e_1,e_2\in E(H)$
such that $\chi(H-\{e_1,e_2\})=\chi(H)-2$.
They conjectured that for every fixed doubly
edge-critical graph $H$ with $\chi(H)=p+1$
and $p\geq3$,
\[
f_H(n,t_{p-1}(n)+1)=\Theta(n^2),
\]
and asked for a more precise determination of this
quantity.
Chen and He~\cite{CH} confirmed the conjecture
and determined the leading coefficient in the
quadratic case.

We study the saturation parameter throughout
\eqref{eq:turan-range} for a family of doubly
edge-critical graphs containing $K_{p+1}$. A graph is obtained from $F$ by \emph{attaching trees}
if it can be constructed from $F$ by successively adding
vertices, each adjacent to exactly one existing vertex.

For a fixed integer $p\geq3$, let $H$ be obtained by
attaching trees to $K_{p+1}$ and taking the disjoint
union with a fixed $(p-1)$-colorable graph $B$,
possibly empty.
Since $\chi(H)=p+1$, deleting two vertex-disjoint
edges $e_1,e_2$ of the underlying clique reduces
its chromatic number to $p-1$.
The resulting $(p-1)$-coloring extends to the
attached trees and $B$, so
$\chi(H-\{e_1,e_2\})=p-1=\chi(H)-2$.
Thus $H$ is doubly edge-critical.

Our third result shows that the saturation parameter
of $H$ differs from that of $K_{p+1}$ by at most
$O_H(n)$ throughout \eqref{eq:turan-range}.

\begin{theorem}\label{thm:attachment}
Let $p\geq3$ be a fixed integer, and let $H$ be a graph
obtained from $K_{p+1}$ as described above.
There exists a constant $C_H>0$ such that for all
sufficiently large $n$ and every integer $m$ satisfying
$t_{p-1}(n)<m\leq t_p(n)$, we have
\[
0\leq f_{p+1}(n,m)-f_H(n,m)\leq C_Hn.
\]
\end{theorem}

The corresponding asymptotic saturation profile
for $H$ is given in Corollary~\ref{cor:poly}.

The remainder of the paper is organized as follows.
In Section~\ref{sec:prelim}, we collect some notation
and preliminary results.
The proof of Theorem~\ref{thm:endpoint} and its
consequence for graph coloring are given in
Section~\ref{sec:endpoint}.
In Section~\ref{sec:blowups}, we use representations
of integers as sums of squares to prove
Theorem~\ref{thm:deletions}.
Section~\ref{sec:transfer} establishes a general
transfer inequality, which is then applied to prove
Theorem~\ref{thm:attachment}.
We conclude in Section~\ref{sec:questions} with
several open problems.

\section{Preliminaries}\label{sec:prelim}

For a positive integer $r$, write $[r]\coloneqq \{1,\ldots,r\}$.
For $v\in V(G)$, let $N_G(v)$ and $d_G(v)\coloneqq |N_G(v)|$
denote its \emph{neighborhood} and \emph{degree},
respectively. Let $\delta(G)$ denote the
\emph{minimum degree} of $G$.
For $X\subseteq V(G)$, write $G-X\coloneqq G[V(G)\setminus X]$.
A \emph{transversal} of a family of pairwise disjoint
vertex sets is a set containing exactly one vertex
from each member of the family.
Subscripts in asymptotic notation indicate the parameters
on which the implicit constants may depend.
All asymptotic estimates in the range
\eqref{eq:turan-range} are uniform in $m$.

We first record two elementary monotonicity properties
of the saturation parameter.
Let $J$ be a graph, let $L'$ be a $J$-free graph,
and let $L$ be a spanning subgraph of $L'$, that is,
$V(L)=V(L')$ and $E(L)\subseteq E(L')$.
Since $L'$ is $J$-free, every $J$-saturating non-edge
of $L$ must also be a $J$-saturating non-edge of $L'$.
Thus $\mathcal S_J(L)\subseteq\mathcal S_J(L')$,
and hence $s_J(L)\leq s_J(L')$.
In particular, $f_J(n,m)$ is nondecreasing in $m$. 

Let $F$ and $H$ be two graphs with $F\subseteq H$,
where $F\subseteq H$ means that $H$ contains a copy
of $F$. Then every $F$-free graph $G$ is $H$-free
and satisfies $\mathcal S_H(G)\subseteq\mathcal S_F(G)$.
Thus $s_H(G)\leq s_F(G)$, which implies
$f_H(n,m)\leq f_F(n,m)$. .

A complete $r$-partite graph on $n$ vertices with
part sizes $a_1,\ldots,a_r$ has
$\frac12(n^2-\sum_{i=1}^ra_i^2)$ edges.
Writing $n=rq+j$ with $0\leq j<r$, we see that
$T_r(n)$ has $r-j$ parts of size $q$ and $j$ parts
of size $q+1$. Thus
\begin{equation}\label{eq:turan-count}
2t_r(n)
=n^2-(r-j)q^2-j(q+1)^2
=\frac{r-1}{r}n^2-\frac{j(r-j)}{r}.
\end{equation}
In particular, $t_r(n)=\frac{r-1}{2r}n^2+O_r(1)$.

We recall the following refinement of Tur\'an's theorem
due to Brouwer.

\begin{theorem}[{\cite{Brouwer}, \cite[Theorem~1]{KP}}]
\label{thm:brouwer}
Let $p\geq2$ and $n\geq2p+1$ be integers.
If $G$ is an $n$-vertex $K_{p+1}$-free graph that
is not $p$-partite, then
\[
e(G)\leq t_p(n)-\left\lfloor\frac{n}{p}\right\rfloor+1.
\]
\end{theorem}

\section{Exact values near the upper Tur\'an threshold}
\label{sec:endpoint}

\subsection{Clique-saturating non-edges}

\begin{proof}[Proof of Theorem~\ref{thm:endpoint}]
Let $q,b,S$ be as in the theorem. Since $n\geq2p+1$,
we have $q\geq2$ and $b\geq3$.

We first establish the upper bounds.
Since only pairs within the parts of $T_p(n)$ can
be saturating in its spanning subgraphs, deleting
any $d$ edges from $T_p(n)$ gives
$f_{p+1}(n,t_p(n)-d)\leq S$. For $d=q$, construction (i) gives $b-1$ nonsaturating
pairs within the part of size $b$.
In construction (ii), we have $q=2$ and $b=3$,
and the pair within each of the two affected parts
is nonsaturating.
Thus both constructions give
$f_{p+1}(n,t_p(n)-q)\leq S-(b-1)$.
It remains to prove the lower bounds and characterize
the extremal graphs.

Let $G$ be an extremal $K_{p+1}$-free graph on
$n$ vertices with $t_p(n)-d$ edges.
By the upper bounds established above, we have
\[
s_{p+1}(G)\leq
\begin{cases}
S, & 0\leq d<q,\\
S-(b-1), & d=q.
\end{cases}
\]
We distinguish two cases according to whether
$G$ is $p$-partite.

\medskip
\noindent\textbf{Case 1. $G$ is not $p$-partite.}

By Theorem~\ref{thm:brouwer}, we have
$e(G)\leq t_p(n)-q+1$, and hence $d\geq q-1$.
Since $d\leq q$, we have $d\in\{q-1,q\}$. If $d=q-1$, then $e(G)=t_p(n)-q+1$.
Adding any nonsaturating non-edge would produce
a $K_{p+1}$-free graph that is not $p$-partite
and has $t_p(n)-q+2$ edges, contradicting
Theorem~\ref{thm:brouwer}.
Thus every non-edge of $G$ is saturating, and
\[
s_{p+1}(G)=\binom n2-e(G)=S+q-1>S,
\]
contradicting the upper bound. Hence $d=q$. Moreover, $G$ has a nonsaturating
non-edge $e$, since otherwise $s_{p+1}(G)=S+q>S-(b-1)$.
Put $L\coloneqq G+e$. Then $L$ is a non-$p$-partite
$K_{p+1}$-free graph with $e(L)=t_p(n)-q+1$
and $s_{p+1}(L)=S+q-1$.

By \cite[Theorem~4]{KP}, the graph $L$ is obtained
from the construction of Kang and Pikhurko.
Since $n\geq2p+1$, \cite[Lemma~5]{KP} gives
integers $n_1,\ldots,n_p$ satisfying
\[
2\leq n_1\leq\cdots\leq n_p,\qquad
\sum_{i=1}^pn_i=n-1,\qquad n_2\leq n_1+1.
\]
Let $P_1,\ldots,P_p$ be pairwise disjoint sets
with $|P_i|=n_i$, and let $\{s,t\}=\{1,2\}$.
Choose a nonempty proper subset $A\subsetneq P_s$
and a vertex $w\in P_t$.
Then $L$ is the join of the $p-2$ independent sets
$P_i$ with $i\notin\{s,t\}$ and a blow-up $F$ of
$C_5$ with cyclic classes
\[
\{z\},\quad A,\quad P_t\setminus\{w\},\quad
P_s\setminus A,\quad \{w\},
\]
where $z$ is an additional vertex.
The structure of $F$ is illustrated in
Figure~\ref{fig:C5-blowup}.

As $n_1\geq n_2-1$, we have
\[
n-1=\sum_{i=1}^pn_i
\geq(n_2-1)+(p-1)n_2=pn_2-1.
\]
Thus $n_1\leq n_2\leq\lfloor n/p\rfloor=q$.
It follows that every cyclic class of $F$ has
size at most $q-1$, and every independent set
outside $F$ has size at least two. 
\begin{figure}
    \centering
    \begin{tikzpicture}[
        vertexclass/.style={
            rectangle,
            draw,
            rounded corners=3pt,
            fill=white,
            minimum width=21mm,
            minimum height=10mm,
            align=center,
            font=\small
        },
        edge/.style={line width=0.7pt}
    ]

    \node[vertexclass] (X1) at (0,2.3)
        {$\{z\}$\\$1$};

    \node[vertexclass] (X2) at (2.6,0.6)
        {$A$\\$|A|$};

    \node[vertexclass] (X3) at (1.6,-2)
        {$P_t\setminus\{w\}$\\$n_t-1$};

    \node[vertexclass] (X4) at (-1.6,-2)
        {$P_s\setminus A$\\$n_s-|A|$};

    \node[vertexclass] (X5) at (-2.6,0.6)
        {$\{w\}$\\$1$};

    \draw[edge] (X1)--(X2)--(X3)--(X4)--(X5)--(X1);

    \node at (0,0) {$F$};

    \end{tikzpicture}
   \caption{The blow-up $F$ of $C_5$ and its class sizes.
Each box represents an independent set, and consecutive
classes are completely joined.}
\label{fig:C5-blowup}
\end{figure}
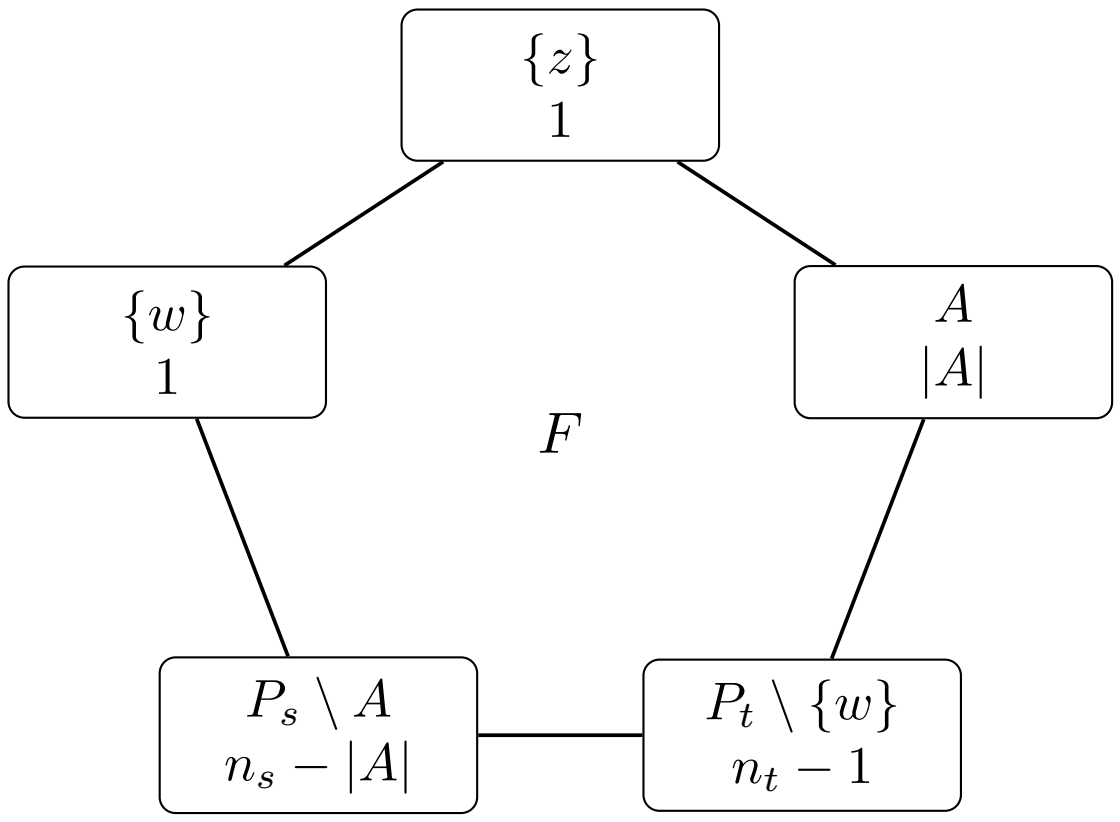

To estimate the number of saturating non-edges lost by
deleting $e$, we first show that every non-edge within an
independent set $P$ outside $F$ remains saturating in $G=L-e$. 
Suppose for a contradiction that $xy$ is a nonsaturating
non-edge of $G$, where $x,y$ belong to an independent
set $P$ outside $F$. Clearly, $x,y$, two adjacent vertices of $F$, and
a transversal of the other $p-3$ independent sets
form a copy of $K_{p+1}$ in $L+xy$.
Since $xy$ is nonsaturating in $G$, every such copy
must contain $e$.

If $e$ has an endpoint in an independent set outside
$F$ other than $P$, we can choose the transversal
to avoid that endpoint, as each such set has size
at least two.
If $e\in E(F)$, we can choose an edge of $F$
different from $e$.
In the remaining case, $e$ joins $P$ and $F$.
Since $F$ contains a copy of $C_5$, we can choose
an edge of $F$ avoiding the endpoint of $e$ in $F$.
In each case, we obtain a copy of $K_{p+1}$ in
$G+xy$, a contradiction. Thus only non-edges of $L$ within $F$ may cease
to be saturating in $G$.

We next characterize the saturating non-edges of $G$
within $F$. More precisely, a non-edge $xy$ of $F$
is saturating in $G$ if and only if $x$ and $y$
have a common neighbor in $G[V(F)]$. 
Suppose that $xy$ is saturating in $G$.
Since $G$ is $K_{p+1}$-free, every copy of $K_{p+1}$
in $G+xy$ contains the edge $xy$.
Moreover, such a copy contains at most $p-2$ vertices
outside $F$, so it contains at least one more vertex
of $F$. Thus $x$ and $y$ have a common neighbor
in $G[V(F)]$.

Conversely, suppose that $x$ and $y$ have a common
neighbor $u$ in $G[V(F)]$.
Then $x,y,u$ form a triangle in $G+xy$.
If $e\in E(F)$, any transversal of the $p-2$
independent sets outside $F$ extends this triangle
to a copy of $K_{p+1}$ in $G+xy$.
If $e\notin E(F)$, we can choose a transversal
avoiding an endpoint of $e$ outside $F$, since
each independent set outside $F$ has at least
two vertices.
In both cases, $G+xy$ contains a copy of $K_{p+1}$,
so $xy$ is saturating in $G$.

We distinguish two cases according to whether
$e\in E(F)$.

First suppose that $e\notin E(F)$.
Then $G[V(F)]=F$.
Since $F$ is a blow-up of $C_5$ with all five cyclic
classes nonempty, every non-edge of $F$ has a
common neighbor in $F$.
By the preceding characterization, every non-edge
of $F$ remains saturating in $G$. Hence
\(s_{p+1}(G)\geq s_{p+1}(L)=S+q-1>S,\)
a contradiction.

Now suppose that $e=uv\in E(F)$.
Let $X_1,\ldots,X_5$ be the cyclic classes of $F$,
with indices taken modulo five, and suppose that
$u\in X_i$ and $v\in X_{i+1}$.
Since $G[V(F)]=F-e$, it remains to determine which
non-edges of $F$ lose all their common neighbors
after deleting $uv$. Note that two vertices in the same cyclic class have common
neighbors in both adjacent classes.
Deleting $uv$ affects at most one of these classes,
so such pairs remain saturating in $G$.
For two vertices in distinct nonadjacent classes,
their common neighborhood in $F$ is precisely the
intermediate cyclic class.
Thus only the following two situations can occur:
\begin{enumerate}[label=(\roman*)]
    \item $|X_{i+1}|=1$, in which case the pairs
    $\{ux:x\in X_{i+2}\}$ become nonsaturating;
    \item $|X_i|=1$, in which case the pairs
    $\{vx:x\in X_{i-1}\}$ become nonsaturating.
\end{enumerate}
Suppose for a contradiction that both situations occur.
Then $X_i=\{u\}$ and $X_{i+1}=\{v\}$.
Deleting $uv$ turns $F$ into a blow-up of a path
on five vertices, so $F-e$ is bipartite.
Thus $G$ is $p$-partite, a contradiction.
Hence at most one of (i) and (ii) can occur.
Since every cyclic class has size at most $q-1$,
at most $q-1$ saturating non-edges of $L$ become
nonsaturating in $G$. Thus
\[
s_{p+1}(G)\geq s_{p+1}(L)-(q-1)
=S>S-(b-1),
\]
a contradiction.

\medskip
\noindent\textbf{Case 2. $G$ is $p$-partite.}

For each $p$-partition of $G$, let $K$ be the
complete $p$-partite graph obtained by adding
all missing edges between distinct parts.
Choose a $p$-partition $P_1,\ldots,P_p$ of $G$
into nonempty independent sets such that the
corresponding complete $p$-partite graph $K$
has the maximum number of edges. Let $a_i\coloneqq |P_i|$ for $i\in[p]$, and set
\[
a\coloneqq\min_{i\in[p]}a_i,\qquad
D\coloneqq t_p(n)-e(K),\qquad
M\coloneqq E(K)\setminus E(G).
\]
Recall that $q=\lfloor n/p\rfloor$ and
$e(G)=t_p(n)-d$, where $0\leq d\leq q$.
Then $1\leq a\leq q$ and $h\coloneqq |M|=d-D$. 

Moving a vertex from a part of size $c$ to a part
of size $a'$ in a complete $p$-partite graph
increases the number of edges by $c-1-a'$.
Whenever $a'<q$, there is another part of size
$c\geq q+1$, since $n\geq pq$.
By successively moving vertices from such parts
to a part of initial size $a$ until it has size $q$,
we obtain
\begin{equation}\label{eq:balance}
D\geq\sum_{a'=a}^{q-1}(q-a')
=\frac{(q-a)(q-a+1)}2
\geq q-a.
\end{equation}
Thus $h=d-D\leq q-D\leq a$.

Let $\ell$ denote the number of nonsaturating
pairs within the parts of $K$. Since 
all missing cross edges are nonsaturating, it follows that 
\begin{equation}\label{eq:all-internal}
s_{p+1}(G)
=\sum_{i=1}^p\binom{a_i}{2}-\ell=\binom n2-e(K)-\ell=S+D-\ell.
\end{equation}

We first show that $\ell=0$ whenever $h<a$.
Suppose that $h<a$, and let $x,y$ be two distinct
vertices in a part $A$ of $K$.
Since every part has size at least $a$, we can choose
$a$ pairwise disjoint transversals
$T_1,\ldots,T_a$ of the other $p-1$ parts.
For each $j\in[a]$, the set $\{x,y\}\cup T_j$
induces a copy of $K_{p+1}$ in $K+xy$.
These copies share only the edge $xy$.
Thus each edge of $M$ destroys at most one of
these copies.
Since $|M|=h<a$, at least one copy remains in $G+xy$.
Hence every pair within a part is saturating in $G$,
and $\ell=0$.  

If $d<q$, then \eqref{eq:balance} gives
$h=d-D\leq q-1-(q-a)=a-1$, so $\ell=0$.
By \eqref{eq:all-internal}, we have
$s_{p+1}(G)=S+D\geq S$.
Equality holds if and only if $D=0$, or equivalently,
$K\cong T_p(n)$.
Thus the extremal graphs are precisely those
obtained from $T_p(n)$ by deleting any $d$ edges. It remains to consider $d=q$.  By the upper bound established above,
$s_{p+1}(G)\leq S-(b-1)$.
If $\ell=0$, then $s_{p+1}(G)=S+D\geq S$,
a contradiction.
Thus $\ell>0$. Recall that $h\leq a$ and $\ell=0$ whenever $h<a$.
Hence $h=a$ and $D=q-a$.
By \eqref{eq:balance}, we have
\(D\geq\frac{D(D+1)}2,\) 
which implies $D\in\{0,1\}$.

The following claim characterizes the structure of $M$.

\begin{claim}\label{claim:missing-edges}
Let $xy$ be a nonsaturating pair in a part $A$ of $K$.
Then there exists a part $C\neq A$ with $|C|=a$
such that every edge of $M$ joins $\{x,y\}$ to $C$,
and every vertex of $C$ is incident with exactly
one edge of $M$.
\end{claim}

\begin{proof}[Proof of the claim.]
Let $\mathcal T$ be the family of all transversals
of the parts distinct from $A$.
For each $e\in M$, define
\[
\mathcal T_e\coloneqq
\{T\in\mathcal T:
e\in E(K[\{x,y\}\cup T])\}.
\]
Since $xy$ is nonsaturating, we have
$\mathcal T=\bigcup_{e\in M}\mathcal T_e$.
Every edge $e\in M$ has an endpoint $z$ in some
part $B\neq A$, and every transversal in
$\mathcal T_e$ must contain $z$. Thus
\[
|\mathcal T_e|
\leq\prod_{P_i\notin\{A,B\}}|P_i|
=\frac{|\mathcal T|}{|B|}
\leq\frac{|\mathcal T|}{a}.
\]
Since $|M|=h=a$, we have
\[
|\mathcal T|
\leq\sum_{e\in M}|\mathcal T_e|
\leq\frac{|M|}{a}|\mathcal T|
=|\mathcal T|.
\]
Hence equality holds throughout. In particular,
$|\mathcal T_e|=|\mathcal T|/a$ for every $e\in M$,
and the sets $\mathcal T_e$ are pairwise disjoint.

We first show that every edge of $M$ joins $x$ or $y$
to a vertex in another part of size $a$.
Recall that $\mathcal T_e\neq\emptyset$ for every $e\in M$.
By the definition of $\mathcal T_e$, no edge of $M$
has an endpoint in $A\setminus\{x,y\}$. Suppose for a contradiction that an edge $e\in M$
joins two distinct parts $B_1,B_2$ other than $A$.
Then
\[
|\mathcal T_e|
=\frac{|\mathcal T|}{|B_1||B_2|}
=\frac{|\mathcal T|}{a},
\]
so $|B_1||B_2|=a$.
Since $|B_1|,|B_2|\geq a$, we must have
$a=1$ and $|B_1|=|B_2|=1$. Recall that $D=q-a\in\{0,1\}$ and $q\geq2$.
Thus $q=2$ and $D=1$.
Since $n\geq2p+1$, we can successively move a vertex
from a part of size at least three to each of
the two singleton parts.
Each move increases the number of edges of the
complete $p$-partite graph by at least one,
giving $D\geq2$, a contradiction. Therefore, every edge $e\in M$ joins $x$ or $y$
to a vertex in some part $B\neq A$.
In this case,
$|\mathcal T_e|=|\mathcal T|/|B|=|\mathcal T|/a$,
so $|B|=a$.

We next show that all edges of $M$ have distinct
endpoints outside $A$ and that these endpoints
belong to the same part. Let $e,f\in M$ be two distinct edges, and let $u,v$
be their respective endpoints outside $A$.
Suppose that $u=v$ or that $u$ and $v$ belong to
distinct parts. Then there exists a transversal
$T$ containing both $u$ and $v$.
By the definitions of $\mathcal T_e$ and $\mathcal T_f$,
we have $T\in\mathcal T_e\cap\mathcal T_f$,
a contradiction. Thus all edges of $M$ join $\{x,y\}$ to a single
part $C$ of size $a$, and their endpoints in $C$
are pairwise distinct.
Since $|M|=|C|=a$, every vertex of $C$ is incident
with exactly one edge of $M$.
This completes the proof of the claim.
\end{proof}

Fix a nonsaturating pair $xy$ in a part $A$, and
let $C$ be the part given by Claim~\ref{claim:missing-edges}.
Since all edges of $M$ lie between $A$ and $C$,
every nonsaturating pair within a part must lie in
either $A$ or $C$ by Claim~\ref{claim:missing-edges}.
Recall that $G$ is extremal, so
$s_{p+1}(G)=S+D-\ell\leq S-(b-1)$.
Thus
\begin{equation}\label{eq:ell-lower}
\ell\geq D+b-1\geq2.
\end{equation}

First suppose that $C$ contains a nonsaturating
pair $uv$. Applying Claim~\ref{claim:missing-edges}
to $uv$, we see that every edge of $M$ is incident
with $u$ or $v$, and every vertex of $A$ is incident
with exactly one edge of $M$.
Thus $C=\{u,v\}$ and $|A|=|C|=a=2$.
Hence $M$ is a perfect matching between $A$ and $C$,
and $\ell=2$.
By \eqref{eq:ell-lower}, we have
$2=\ell\geq D+b-1\geq2$, which gives $D=0$ and $b=3$.
Therefore, $s_{p+1}(G)=S-(b-1)$.
Moreover, $q=D+a=2$ and $K\cong T_p(n)$,
so $G$ is obtained from $T_p(n)$ by deleting
a perfect matching between two parts of size two.

Now suppose that $C$ contains no nonsaturating pair.
Then every nonsaturating pair within a part lies in $A$.
By Claim~\ref{claim:missing-edges}, each such pair
must contain all endpoints in $A$ of the edges of $M$.
If these edges have two distinct endpoints in $A$,
then $\ell\leq1$, contradicting \eqref{eq:ell-lower}.
Thus all edges of $M$ share a common endpoint $v\in A$,
and $\ell\leq|A|-1$.

We next show that
\begin{equation}\label{eq:part-bound}
D\geq|A|-b.
\end{equation}
If $|A|\leq b$, the inequality follows from $D\geq0$.
Suppose that $|A|>b$. Since $n\leq pb$, there is another part of size at most
$b-1$. 
Moving one vertex from $A$ to that part increases
the number of edges of the complete $p$-partite
graph by at least $|A|-b$.
Since its number of edges cannot exceed $t_p(n)$,
we obtain \eqref{eq:part-bound}. 

Combining \eqref{eq:ell-lower} and \eqref{eq:part-bound}
with $\ell\leq|A|-1$, we obtain
\[
D+b-1\leq\ell\leq|A|-1\leq D+b-1.
\]
Thus equality holds throughout. In particular,
$s_{p+1}(G)=S-(b-1)$, $|A|=b+D$, and
$|C|=a=q-D$. By Claim~\ref{claim:missing-edges}, the vertex $v$
has no neighbor in $C$ in $G$.
Moving $v$ from $A$ to $C$ therefore gives another
$p$-partition of $G$.
By the maximality of $e(K)$, we have
\[
|A|-|C|-1=b-q+2D-1\leq0.
\]
Since $b\geq q$ and $D$ is a nonnegative integer,
we obtain $D=0$.
Hence $K\cong T_p(n)$, $|A|=b$, and $|C|=q$.
Thus $G$ is obtained from $T_p(n)$ by deleting
all edges between a vertex in a part of size $b$
and another part of size $q$. Together with the constructions given at the
beginning of the proof, this completes the proof.
\end{proof}

\subsection{A coloring analogue}

We now derive a consequence of Theorem~\ref{thm:endpoint}
for graph coloring.
For a graph $G$ with $\chi(G)\leq p$, define
\[
\mathcal R_p(G)\coloneqq
\left\{
uv\in\binom{V(G)}{2}\setminus E(G):
\chi(G+uv)>p
\right\},
\]
the set of non-edges whose addition destroys
$p$-colorability.

\begin{cor}\label{cor:timetable}
Let $p,n,q,b,S$ be as in Theorem~\ref{thm:endpoint}.
For every integer $0\leq d\leq q$, the minimum of
$|\mathcal R_p(G)|$ over all $p$-colorable graphs $G$
on $n$ vertices with $t_p(n)-d$ edges is
\[
\begin{cases}
S, & 0\leq d<q,\\
S-(b-1), & d=q.
\end{cases}
\]
Moreover, equality holds precisely for the graphs
described in Theorem~\ref{thm:endpoint}.
\end{cor}

\begin{proof}
Every $p$-colorable graph $G$ is $K_{p+1}$-free and
satisfies $\mathcal S_{K_{p+1}}(G)\subseteq\mathcal R_p(G)$.
Thus
\[
|\mathcal R_p(G)|\geq s_{p+1}(G)
\geq f_{p+1}(n,t_p(n)-d).
\]
By Theorem~\ref{thm:endpoint}, it suffices to show that
every extremal graph described in the theorem
attains the lower bound.

Let $G$ be such an extremal graph, and let
$V_1,\ldots,V_p$ be the parts of the corresponding
Tur\'an graph $T_p(n)$.
Adding a missing edge between distinct parts
preserves $p$-partiteness, so
\[
\mathcal S_{K_{p+1}}(G)
\subseteq\mathcal R_p(G)
\subseteq\bigcup_{i=1}^{p}\binom{V_i}{2}.
\]
In particular, $|\mathcal R_p(G)|\leq S$.
For $0\leq d<q$, Theorem~\ref{thm:endpoint} gives
$s_{p+1}(G)=S$, and hence $|\mathcal R_p(G)|=S$.

Now suppose that $d=q$.
 In construction (i), let $v$ be a vertex in a part
$A$ of size $b$, and let $C$ be a part of size $q$.
The graph $G$ is obtained by deleting all edges
between $v$ and $C$ from $T_p(n)$. For every $u\in A\setminus\{v\}$, moving $v$ from
$A$ to $C$ gives a $p$-partition of $G+vu$.
Thus the $b-1$ pairs $vu$ with $u\in A\setminus\{v\}$
do not belong to $\mathcal R_p(G)$. In construction (ii), we have $q=2$ and $b=3$.
Adding the
non-edge within either affected part produces a
path on four vertices in the subgraph induced by
these two parts.
Thus the resulting graph is still $p$-partite,
and neither of these two non-edges belongs to
$\mathcal R_p(G)$. In either construction, at least $b-1$ of the $S$
pairs within the original parts do not belong to
$\mathcal R_p(G)$. Hence
\[
S-(b-1)=s_{p+1}(G)
\leq|\mathcal R_p(G)|
\leq S-(b-1),
\]
as required.
\end{proof}

\section{Blow-ups with prescribed edge counts}
\label{sec:blowups}

In this section, we prove Theorem~\ref{thm:deletions}
by combining the asymptotically optimal blow-up
construction of Wang, Yang, and Zheng~\cite{WYZ}
with representations of integers as sums of squares.

\subsection{Integer representations}

We establish several integer representation lemmas
that allow us to adjust the class sizes of a blow-up
while preserving its total number of vertices.
We begin with Legendre's three-square theorem.

\begin{theorem}[{\cite{Grosswald}}]
\label{thm:three-square}
A nonnegative integer $N$ can be expressed as a sum of
three integer squares if and only if it is not of the form
\[
N=4^\alpha(8\beta+7),
\]
where $\alpha$ and $\beta$ are nonnegative integers.
\end{theorem}

For integers $t,u,v,w$, define
\[
\mathbf v(t,u,v,w)\coloneqq \frac14
(t+u+v+w,\ t+u-v-w,\ t-u+v-w,\ t-u-v+w).
\]
A direct calculation gives
\begin{equation}\label{eq:four-transform}
\sum_{i=1}^4\mathbf v_i=t,\qquad
\sum_{i=1}^4\mathbf v_i^2
=\frac{t^2+u^2+v^2+w^2}{4},
\end{equation}
where $\mathbf v_i$ denotes the $i$th coordinate of
$\mathbf v(t,u,v,w)$.

\begin{lemma}\label{lem:norm}
Let $D\geq0$ and $r\geq2$ be integers.
There exist integers $\delta_1,\ldots,\delta_r$ satisfying
\[
\sum_{i=1}^r\delta_i=0,\qquad
D'\coloneqq \frac12\sum_{i=1}^r\delta_i^2\leq D,
\]
such that
\[
\left\{
\begin{aligned}
D-D'&=O(D^{1/2}+1), &&\text{if }r=2,\\
D-D'&=O(D^{1/4}+1), &&\text{if }r=3,\\
D-D'&\leq1,        &&\text{if }r=4,\\
D-D'&=0,           &&\text{if }r\geq5.
\end{aligned}
\right.
\]
Moreover, if $r=4$ and $2D$ is a sum of three squares,
then one can take $D'=D$.
In all cases, $|\delta_i|\leq\sqrt{2D}$ for every $i\in[r]$.
\end{lemma}

\begin{proof}
For $D=0$, take $\delta_i\coloneqq 0$ for every $i\in[r]$.
We may therefore assume that $D\geq1$.

For $r=2$, let $a\coloneqq\lfloor\sqrt D\rfloor$ and take
$(\delta_1,\delta_2)\coloneqq (a,-a)$.
Then $D'=a^2\leq D$ and
\[
0\leq D-D'<2a+1=O(D^{1/2}+1).
\]

For $r=3$, set
$a\coloneqq\lfloor\sqrt{D/3}\rfloor$,
$R\coloneqq D-3a^2$, and $b\coloneqq\lfloor\sqrt R\rfloor$.
Take $(\delta_1,\delta_2,\delta_3)\coloneqq (a+b,a-b,-2a)$.
Then $\sum_{i=1}^3\delta_i=0$ and
\[
D'=\frac12\bigl((a+b)^2+(a-b)^2+4a^2\bigr)
=3a^2+b^2\leq D.
\]
Since $0\leq R<6a+3=O(D^{1/2}+1)$, we have
\[
0\leq D-D'=R-b^2<2b+1=O(D^{1/4}+1).
\]

For $r=4$, we first find an integer $D'\in\{D,D-1\}$
such that $2D'$ is a sum of three squares. If $D$ is odd, then $2D\equiv2$ or $6\pmod8$.
By Theorem~\ref{thm:three-square}, $2D$ is a sum
of three squares. If $2D$ is a sum of three squares, take $D'\coloneqq D$.
Otherwise, $D$ must be even, and we take $D'\coloneqq D-1$.
Then $D'$ is odd, so $2D'$ is a sum of three squares
by the same argument.

Let $u,v,w$ be integers satisfying
$u^2+v^2+w^2=2D'$.
Since $k^2\equiv k\pmod2$ for every integer $k$,
we have $u+v+w\equiv u^2+v^2+w^2=2D'\equiv0\pmod2$.
Thus all four numerators in $2\mathbf v(0,u,v,w)$
are even, and hence
$2\mathbf v(0,u,v,w)\in\mathbb Z^4$.
Taking
\((\delta_1,\delta_2,\delta_3,\delta_4)
\coloneqq 2\mathbf v(0,u,v,w),\)
we obtain from \eqref{eq:four-transform} that
$\sum_{i=1}^4\delta_i=0$ and
$\frac12\sum_{i=1}^4\delta_i^2=D'$.
By construction, $0\leq D-D'\leq1$.

For $r\geq5$, we consider a vector of the form
\[
(\delta_1,\ldots,\delta_r)
\coloneqq\bigl(\mathbf v(-1,u,v,w),1,
\underbrace{0,\ldots,0}_{r-5}\bigr),
\]
where $u,v,w$ are integers to be chosen.
By \eqref{eq:four-transform}, its coordinates sum
to zero and their squared sum is
\(\frac{1+u^2+v^2+w^2}{4}+1.\) 
To make this squared sum equal to $2D$, we require
$u^2+v^2+w^2=8D-5$.
Since $D\geq1$ and $8D-5\equiv3\pmod8$,
Theorem~\ref{thm:three-square} guarantees the existence
of such integers $u,v,w$.

Since $u^2+v^2+w^2\equiv3\pmod4$ and every integer
square is congruent to $0$ or $1$ modulo four,
the integers $u,v,w$ are all odd.
Changing the sign of $u$ changes $u+v+w$ by $2$
modulo four, so we may assume that
$u+v+w\equiv1\pmod4$.
The first numerator in $\mathbf v(-1,u,v,w)$
is then divisible by four, and each of the other
three differs from it by twice the sum of two
odd integers.
Thus $\mathbf v(-1,u,v,w)\in\mathbb Z^4$.
By \eqref{eq:four-transform}, we obtain
$\sum_{i=1}^r\delta_i=0$ and
$D'=\frac12\sum_{i=1}^r\delta_i^2=D$.

In all cases,
$\delta_i^2\leq\sum_{j=1}^r\delta_j^2=2D'\leq2D$,
so $|\delta_i|\leq\sqrt{2D}$ for every $i\in[r]$.
\end{proof}

The following lemma ensures that the edge surplus
in the construction for $p=5$ can be eliminated exactly
by applying Lemma~\ref{lem:norm} with $r=4$.

\begin{lemma}\label{lem:residue}
Let $n,m$ be integers, and let $I$ and $J$ be intervals of
eight and four consecutive integers, respectively.
Suppose that
\[
D(a,b)\coloneqq 6a^2+4(n-4a)b-m\geq0
\]
for every $(a,b)\in I\times J$.
Then there exists a pair $(a,b)\in I\times J$
such that $2D(a,b)$ is a sum of three squares.
\end{lemma}

\begin{proof}
Write $D\coloneqq D(a,b)$. Since $D\equiv m\pmod2$,
if $m$ is odd, then $2D\equiv2$ or $6\pmod8$.
By Theorem~\ref{thm:three-square}, every choice of
$(a,b)\in I\times J$ satisfies the conclusion.
We may therefore assume that $m$ is even. 

Note that  if $D\equiv2\pmod4$, then $2D=4(D/2)$ with
$D/2$ odd. By Theorem~\ref{thm:three-square},
$2D$ is a sum of three squares if and only if
$D/2\not\equiv7\pmod8$, or equivalently,
$D\not\equiv14\pmod{16}$.
Similarly, if $D\equiv8\pmod{16}$, then
$2D=16(D/8)$ with $D/8$ odd, so $2D$ is a sum
of three squares if and only if
$D\not\equiv56\pmod{64}$. Therefore, it suffices to find a pair $(a,b)\in I\times J$
satisfying one of the following conditions:
\begin{equation}\label{eq:residue-good}
\left\{
\begin{aligned}
&D\equiv2\pmod4
\quad\text{and}\quad D\not\equiv14\pmod{16},\\
&D\equiv8\pmod{16}
\quad\text{and}\quad D\not\equiv56\pmod{64}.
\end{aligned}
\right.
\end{equation}
By the definition of $D(a,b)$, we have
\begin{equation}\label{eq:residue-mod16}
D(a,b)\equiv6a^2+4nb-m\pmod{16}.
\end{equation}
We distinguish three cases according to the residues
of $m$ and $n$ modulo four. 

\smallskip
\noindent\textbf{Case 1. $m\equiv2\pmod4$.}
Fix $b\in J$. Since $I$ consists of eight consecutive
integers, we can choose $a_1,a_2\in I$ such that
$a_1\equiv0\pmod4$ and $a_2\equiv2\pmod4$.
Both $a_1$ and $a_2$ are even, so
\[
D(a_i,b)\equiv-m\equiv2\pmod4,
\qquad i=1,2.
\]
Moreover, $6a_1^2\equiv0\pmod{16}$ and
$6a_2^2\equiv8\pmod{16}$.
By \eqref{eq:residue-mod16}, we have
\[
D(a_1,b)\equiv4nb-m\pmod{16},\qquad
D(a_2,b)\equiv8+4nb-m\pmod{16}.
\]
Thus $D(a_1,b)$ and $D(a_2,b)$ cannot both be
congruent to $14$ modulo sixteen.
At least one of them is therefore congruent to
$2$, $6$, or $10$ modulo sixteen, satisfying
the first condition in \eqref{eq:residue-good}. 

\smallskip
\noindent\textbf{Case 2. $4\mid m$ and $4\nmid n$.}
Choose an odd integer $a\in I$ and two consecutive
integers $b,b+1\in J$.
Since $a^2\equiv1\pmod4$ and $4\mid m$, we have
$D(a,b)\equiv D(a,b+1)\equiv2\pmod4$.
Moreover,
\[
D(a,b+1)-D(a,b)
=4(n-4a)\equiv4n\not\equiv0\pmod{16}.
\]
Thus $D(a,b)$ and $D(a,b+1)$ cannot both be
congruent to $14$ modulo sixteen.
At least one of them satisfies the first condition
in \eqref{eq:residue-good}.

\smallskip
\noindent\textbf{Case 3. $4\mid m$ and $4\mid n$.}
Choose an odd integer $a\in I$.
Since $a^2\equiv1\pmod8$ and $4\mid n$,
\eqref{eq:residue-mod16} gives
$D(a,b)\equiv6-m\pmod{16}$ for every $b\in J$.
As $4\mid m$, we have
\[
D(a,b)\equiv
\begin{cases}
6\pmod{16}, & m\equiv0\pmod{16},\\
2\pmod{16}, & m\equiv4\pmod{16},\\
14\pmod{16}, & m\equiv8\pmod{16},\\
10\pmod{16}, & m\equiv12\pmod{16}.
\end{cases}
\]
Thus the first condition in \eqref{eq:residue-good}
is satisfied unless $m\equiv8\pmod{16}$.

It remains to consider $m\equiv8\pmod{16}$.
We now seek a pair $(a,b)$ satisfying the second
condition in \eqref{eq:residue-good}.
Fix $b\in J$ and choose $a_1,a_2\in I$ such that
$a_1\equiv0\pmod8$ and $a_2\equiv4\pmod8$.
Since both $a_1$ and $a_2$ are divisible by four,
\eqref{eq:residue-mod16} gives
$D(a_i,b)\equiv8\pmod{16}$ for $i=1,2$.
Moreover, since $64\mid16a_ib$ for $i=1,2$,
we have
\[
D(a_2,b)-D(a_1,b)
\equiv6(a_2^2-a_1^2)
\equiv32\pmod{64}.
\]
Thus $D(a_1,b)$ and $D(a_2,b)$ cannot both be
congruent to $56$ modulo sixty-four.
At least one of them is therefore congruent to
$8$, $24$, or $40$ modulo sixty-four, satisfying
the second condition in \eqref{eq:residue-good}.

In all cases, there exists a pair $(a,b)\in I\times J$
satisfying \eqref{eq:residue-good}, as required.
\end{proof}

We also need an integer representation with a prescribed
coordinate sum, which will be used near the upper Tur\'an
threshold.

\begin{lemma}\label{lem:five}
Let $d\geq0$ and $0\leq j\leq4$ be integers.
There exist integers $z_1,\ldots,z_5$ such that
\[
\sum_{i=1}^5z_i=j,\qquad
\sum_{i=1}^5z_i^2=j+2d.
\]
\end{lemma}

\begin{proof}
For $j=0$, the result follows directly from
Lemma~\ref{lem:norm} with $r=5$ and $D=d$.
We may therefore assume that $1\leq j\leq4$.
Let $t\coloneqq 0$ when $j$ is odd and $t\coloneqq 1$ when $j$ is even,
and set $s\coloneqq j-t$. Then $t^2=t$ and $s\in\{1,3\}$.

Consider a vector of the form
\[
(z_1,\ldots,z_5)
\coloneqq\bigl(\mathbf v(s,u,v,w),t\bigr),
\]
where $u,v,w$ are integers to be chosen.
By \eqref{eq:four-transform}, its coordinates sum to
$s+t=j$. To make the sum of their squares equal to
$j+2d$, we require
\[
u^2+v^2+w^2
=4(j+2d-t^2)-s^2
=8d+4s-s^2=8d+3,
\]
where the last equality follows from $s\in\{1,3\}$.
Since $8d+3\equiv3\pmod8$,
Theorem~\ref{thm:three-square} guarantees the
existence of such integers $u,v,w$. Moreover, 
$u^2+v^2+w^2\equiv3\pmod4$, so $u,v,w$
are all odd. As $s$ is also odd, we may change the sign of $u$
if necessary to ensure that $s+u+v+w\equiv0\pmod4$.
As in the proof of Lemma~\ref{lem:norm},
this gives $\mathbf v(s,u,v,w)\in\mathbb Z^4$.   By \eqref{eq:four-transform}, we have
\[
\sum_{i=1}^5z_i=s+t=j,\qquad
\sum_{i=1}^5z_i^2
=\frac{s^2+u^2+v^2+w^2}{4}+t^2=j+2d,
\]
as required.
\end{proof}

\subsection{Proof of Theorem~\ref{thm:deletions}}

We first recall the asymptotic formula of Wang, Yang,
and Zheng~\cite{WYZ}.
Fix $p\geq3$ and put $r\coloneqq p-1$. For $m$ satisfying
\eqref{eq:turan-range}, let
\[
\lambda\coloneqq \frac{m-t_r(n)}{t_p(n)-t_r(n)}.
\]
Put $A_p\coloneqq 4p^2-11p+8$. For $\lambda\in[0,1]$,
let $x_p(\lambda)$ be the unique positive root of
\[
p^3A_pX^4-2p^2(p-2)^2X^3
-2p(p-2)\lambda X-\lambda^2=0,
\]
and set
\[
\begin{aligned}
y_p(\lambda)
\coloneqq\frac{\lambda}{2prx_p(\lambda)}
+\frac{p-2}{r}\left(1-\frac{x_p(\lambda)}2\right), \qquad 
\Phi_p(\lambda)
\coloneqq\frac12\left(x_p(\lambda)^2
+\frac{y_p(\lambda)^2}{r}\right).
\end{aligned}
\]
By \cite[Theorem~1.3]{WYZ}, we have
\begin{equation}\label{eq:profile}
f_{p+1}(n,m)=\Phi_p(\lambda)n^2+O_p(n),
\end{equation}
uniformly for $m$ satisfying \eqref{eq:turan-range}.  By \cite[Lemma~2.1]{WYZ}, the functions $x_p$, $y_p$,
and $\Phi_p$ are continuously differentiable on
$[0,1]$, and
\begin{equation}\label{eq:feasibility}
x_p(\lambda)>0,\qquad
0<y_p(\lambda)\leq1-x_p(\lambda).
\end{equation}
Thus $x_p$ and $y_p$ are bounded away from zero
on $[0,1]$. Moreover, by the mean value theorem,
there exists a constant $L_p>0$ such that
\begin{equation}\label{eq:lipschitz}
|\Phi_p(\lambda)-\Phi_p(\mu)|
\leq L_p|\lambda-\mu|
\end{equation}
for all $\lambda,\mu\in[0,1]$.
The endpoint values are
\begin{equation}\label{eq:profile-endpoints}
\Phi_p(0)=\frac{2(p-2)^2}{pA_p},
\qquad
\Phi_p(1)=\frac1{2p}.
\end{equation}

\begin{proof}[Proof of Theorem~\ref{thm:deletions}]
By \eqref{eq:profile}, it suffices to construct
an $n$-vertex $K_{p+1}$-free graph $G$ with exactly
$m$ edges satisfying
$s_{p+1}(G)\leq\Phi_p(\lambda)n^2+O_p(n)$
and the asserted bounds on the number of edge deletions.

For a blow-up $L$ of $B_p$, write $v_i\coloneqq |V_i|$
for $0\leq i\leq r$ and $u_i\coloneqq |U_i|$ for $i\in[r]$.
By the definition of $B_p$, the graph $L$ is
$p$-partite with parts $V_0$ and $V_i\cup U_i$
for $i\in[r]$, and
\begin{equation}\label{eq:blowup-edges}
e(L)=\sum_{1\leq i<j\leq r}(v_i+u_i)(v_j+u_j)
+v_0\sum_{i=1}^r v_i.
\end{equation}
If $V_0,V_1,\ldots,V_r$ are nonempty, then
\cite[Lemma~2.2]{WYZ} gives
\begin{equation}\label{eq:blowup-sat}
s_{p+1}(L)=\sum_{i=0}^r\binom{v_i}{2}.
\end{equation}

\medskip
\noindent\textbf{Reduction to an initial blow-up.}
Suppose that $H_0$ is an $n$-vertex blow-up of $B_p$
with class sizes $|V_0|=s$, $|V_i|=b$, and
$|U_i|=a-b$ for every $i\in[r]$, where $a\geq b$
and $s,b=\Omega_p(n)$.
Put $D\coloneqq e(H_0)-m$ and assume that
\begin{equation}\label{eq:surplus}
0\leq D=O_p(n)
\end{equation}
and $s_{p+1}(H_0)=\Phi_p(\lambda)n^2+O_p(n)$.
For $p=5$, we additionally require that $2D$ is
a sum of three squares.
We show that such a blow-up yields a graph satisfying
the conclusion of the theorem.

By Lemma~\ref{lem:norm}, choose integers
$\delta_1,\ldots,\delta_r$ satisfying
$\sum_{i=1}^r\delta_i=0$ and
$D'\coloneqq \frac12\sum_{i=1}^r\delta_i^2\leq D$,
with the corresponding bounds on $D-D'$. Keep the sizes of $V_0$ and all $U_i$ unchanged,
and replace the size of each $V_i$ by $b+\delta_i$.
Since $\sum_{i=1}^r\delta_i=0$, the resulting blow-up
$H_1$ has $n$ vertices.
Moreover, $b=\Omega_p(n)$ and
$|\delta_i|\leq\sqrt{2D}=O_p(\sqrt n)$,
so all classes $V_1,\ldots,V_r$ remain nonempty
for sufficiently large $n$.  Moreover, the number of edges incident with $V_0$ is unchanged,
and the parts $V_i\cup U_i$ now have sizes
$a+\delta_i$. Their total size remains unchanged.
By \eqref{eq:blowup-edges},
\[
\begin{aligned}
e(H_0)-e(H_1)
&=\frac12\sum_{i=1}^r
\bigl((a+\delta_i)^2-a^2\bigr)\\
&=a\sum_{i=1}^r\delta_i
+\frac12\sum_{i=1}^r\delta_i^2=D'.
\end{aligned}
\]
Together with \eqref{eq:surplus}, this gives
$e(H_1)=m+D-D'$. By \eqref{eq:blowup-sat}, we also have
\[
\begin{aligned}
s_{p+1}(H_1)-s_{p+1}(H_0)
&=\sum_{i=1}^r
\left(\binom{b+\delta_i}{2}-\binom b2\right)\\
&=\frac{2b-1}{2}\sum_{i=1}^r\delta_i
+\frac12\sum_{i=1}^r\delta_i^2=D'.
\end{aligned}
\]
Since $D'\leq D=O_p(n)$, we obtain
$s_{p+1}(H_1)=\Phi_p(\lambda)n^2+O_p(n)$.

Delete $D-D'$ edges from $H_1$ to obtain a graph
$G$ with exactly $m$ edges.
The graph $G$ remains $p$-partite and hence
$K_{p+1}$-free.
By the monotonicity under edge deletion and
\eqref{eq:profile}, we have
$s_{p+1}(G)\leq s_{p+1}(H_1)
=f_{p+1}(n,m)+O_p(n)$. By Lemma~\ref{lem:norm} and $D=O_p(n)$, the number
of deleted edges is $O(\sqrt n)$ for $p=3$ and
$O(n^{1/4})$ for $p=4$.
For $p\geq6$, we can take $D'=D$.
For $p=5$, the additional assumption that $2D$ is
a sum of three squares also gives $D'=D$.
Thus no edge deletion is needed for $p\geq5$.

We now construct an initial blow-up $H_0$ satisfying
the above conditions, or directly construct a blow-up
satisfying the conclusion of the theorem.

Let $C\coloneqq 36pr^2$. We distinguish two cases according
to whether $\lambda+C/n$ exceeds $1$.

\medskip
\noindent\textbf{Case 1. $\lambda\leq1-C/n$.}
Set $\lambda'\coloneqq \lambda+C/n$ and put
$x\coloneqq x_p(\lambda')$ and $y\coloneqq y_p(\lambda')$.
Let $a_0$, $b_0$, and $s_0$ denote the target sizes
of $V_i\cup U_i$, $V_i$ ($i\in[r]$), and $V_0$,
respectively. Set
\[
a_0\coloneqq \frac{(1-x)n}{r},\qquad
b_0\coloneqq \frac{yn}{r},\qquad
s_0\coloneqq xn.
\]
By \eqref{eq:feasibility}, we have $a_0\geq b_0$,
$s_0,b_0=\Omega_p(n)$, and $s_0+ra_0=n$.
The corresponding edge-count expression is
\[
\begin{aligned}
E_0
&\coloneqq\binom r2a_0^2+rs_0b_0\\
&=\left(\frac{r-1}{2r}(1-x)^2+xy\right)n^2\\
&=\left(\frac{r-1}{2r}
+\frac{\lambda'}{2pr}\right)n^2,
\end{aligned}
\]
where the last equality follows from the definition
of $y_p(\lambda')$.
By \eqref{eq:turan-count} and the definition of
$\lambda$, we have
\[
m=\left(\frac{r-1}{2r}
+\frac{\lambda}{2pr}\right)n^2+O_p(1).
\]
Since $\lambda'-\lambda=C/n$, we obtain
$E_0-m=Cn/(2pr)+O_p(1)$.

We now choose integer class sizes close to the
target sizes. Let
\[
I\coloneqq \{\lfloor a_0\rfloor,\ldots,\lfloor a_0\rfloor+7\},
\qquad
J\coloneqq \{\lfloor b_0\rfloor-3,\ldots,\lfloor b_0\rfloor\}.
\]
For each $(a,b)\in I\times J$, set $s\coloneqq n-ra$.
Since $a_0\geq b_0$, we have
$a\geq\lfloor a_0\rfloor\geq\lfloor b_0\rfloor\geq b$.
Moreover,
\begin{equation}\label{eq:aa0}
|a-a_0|\leq7,\qquad |b-b_0|\leq4,\qquad
|s-s_0|=r|a-a_0|\leq7r.
\end{equation}
Since $s_0,b_0=\Omega_p(n)$, these bounds give
$s,b=\Omega_p(n)$ for sufficiently large $n$.
Let $H_0$ be the blow-up of $B_p$ with class sizes
$|V_0|=s$, $|V_i|=b$, and $|U_i|=a-b$
for every $i\in[r]$.
Then $H_0$ has $s+ra=n$ vertices, and all the classes
$V_0,V_1,\ldots,V_r$ are nonempty.

We first show that $H_0$ satisfies \eqref{eq:surplus}.
By \eqref{eq:blowup-edges}, we have
$e(H_0)=\binom r2a^2+rsb$.
Since $s+ra=s_0+ra_0=n$ and $a_0\geq b_0$,
we have $a,a_0,b_0\leq n/r$ and $0<s\leq n$.
By \eqref{eq:aa0}, we obtain
\[
\begin{aligned}
|e(H_0)-E_0|
&\leq\binom r2|a-a_0|(a+a_0)
+r|s-s_0|b_0+rs|b-b_0|\\
&\leq7(r-1)n+7rn+4rn\\
&=(18r-7)n.
\end{aligned}
\]
Since $E_0-m=Cn/(2pr)+O_p(1)$ and $C=36pr^2$,
the edge surplus satisfies
\[
\begin{aligned}
D
&=e(H_0)-m\\
&=(e(H_0)-E_0)+(E_0-m)\\
&\geq-(18r-7)n+\frac{C}{2pr}n-O_p(1)\\
&=7n-O_p(1)>0
\end{aligned}
\]
for sufficiently large $n$.
Moreover, $D\leq|e(H_0)-E_0|+|E_0-m|=O_p(n)$.
Thus \eqref{eq:surplus} holds for every
$(a,b)\in I\times J$.

We next estimate the number of saturating non-edges
of $H_0$. Since $s=s_0+O_p(1)$ and $b=b_0+O(1)$,
by \eqref{eq:blowup-sat} and the definition of
$\Phi_p$, we have
\[
\begin{aligned}
s_{p+1}(H_0)
&=\binom{s}{2}+r\binom b2\\
&=\frac12(s_0^2+rb_0^2)+O_p(n)\\
&=\Phi_p(\lambda')n^2+O_p(n).
\end{aligned}
\]
By \eqref{eq:lipschitz} and $\lambda'-\lambda=C/n$,
we have $n^2|\Phi_p(\lambda')-\Phi_p(\lambda)|=O_p(n)$.
Thus $s_{p+1}(H_0)=\Phi_p(\lambda)n^2+O_p(n)$.

For $p=5$, we additionally need to ensure that $2D$
is a sum of three squares.
Since $r=4$ and $s=n-4a$, the edge surplus is
\[
D(a,b)\coloneqq e(H_0)-m=6a^2+4(n-4a)b-m.
\]
The intervals $I$ and $J$ consist of eight and four
consecutive integers, respectively, and we have shown
that $D(a,b)\geq0$ for every $(a,b)\in I\times J$.
By Lemma~\ref{lem:residue}, we can choose
$(a,b)\in I\times J$ such that $2D(a,b)$ is a sum
of three squares. For $p\neq5$, any choice of
$(a,b)\in I\times J$ suffices.

The resulting blow-up $H_0$ satisfies all the
conditions of the reduction, which completes
the proof in Case~1.

\medskip
\noindent\textbf{Case 2. $\lambda>1-C/n$.}
Put $d\coloneqq t_p(n)-m$. Since $1-\lambda<C/n$,
by the definition of $\lambda$ and
\eqref{eq:turan-count}, we have
$d=(1-\lambda)(t_p(n)-t_r(n))=O_p(n)$.
By \eqref{eq:lipschitz} and
\eqref{eq:profile-endpoints}, we also have
$\Phi_p(\lambda)n^2=n^2/(2p)+O_p(n)$.

Note that every complete $p$-partite graph $Q$
on $n$ vertices with nonempty parts is a blow-up
of $B_p$ with all $U_i$ empty.
If $e(Q)\geq m$, then
$0\leq e(Q)-m\leq d=O_p(n)$.
Since every non-edge of $Q$ is saturating,
we have
\begin{equation}\label{eq:near-turan-sat}
s_{p+1}(Q)=\binom n2-e(Q)
=\frac{n^2}{2p}+O_p(n)
=\Phi_p(\lambda)n^2+O_p(n).
\end{equation}
If $d=0$, then $G\coloneqq T_p(n)$ satisfies the conclusion
of the theorem.
We may therefore assume that $d\geq1$.

First suppose that $p\in\{3,4\}$.
We construct an initial blow-up $H_0$ with $p-1$
parts of equal size to apply the reduction above.
Write $n=pq_0+j$, where $0\leq j<p$.
The Tur\'an graph $T_p(n)$ has $p-j$ parts of size
$q_0$ and $j$ parts of size $q_0+1$.
Since $\max\{p-j,j\}\geq p-1$ unless $p=4$
and $j=2$, the graph $T_p(n)$ has at least $p-1$
parts of equal size except in this case.

If $p=4$ and $j=2$, replace the part sizes
$(q_0+1,q_0+1,q_0,q_0)$ by
$(q_0+2,q_0,q_0,q_0)$.
This decreases the number of edges by exactly one,
since
\[
\frac12\bigl((q_0+2)^2+3q_0^2
-2(q_0+1)^2-2q_0^2\bigr)=1.
\]
Let $H_0$ be the resulting complete $4$-partite
graph in this exceptional case, and let
$H_0\coloneqq T_p(n)$ otherwise.
In either case, $H_0$ has $p-1$ parts of equal size
and satisfies $t_p(n)-1\leq e(H_0)\leq t_p(n)$. Take these equal parts as $V_1,\ldots,V_r$
and the remaining part as $V_0$, with all $U_i$
empty. Then $a=b$ and $s,b=\Omega_p(n)$.
Since $d\geq1$, we have
$0\leq D=e(H_0)-m\leq d=O_p(n)$.
Moreover, by \eqref{eq:near-turan-sat},
$s_{p+1}(H_0)=\Phi_p(\lambda)n^2+O_p(n)$.
Thus $H_0$ satisfies all the conditions of the
reduction, which yields the required graph $G$.

Now suppose that $p\geq5$.
We construct a complete $p$-partite graph $G$
with exactly $m$ edges by adjusting the sizes
of five parts of $T_p(n)$.

Put $q_0\coloneqq\lfloor n/p\rfloor$.
Choose five parts of $T_p(n)$, including at least
one part of size $q_0$.
These five parts consist of $5-j$ parts of size
$q_0$ and $j$ parts of size $q_0+1$ for some
$0\leq j\leq4$.
We replace their sizes by
$q_0+z_1,\ldots,q_0+z_5$, leaving all other
parts unchanged, where $z_1,\ldots,z_5$ are
integers to be chosen. To preserve the total number of vertices, we
require $\sum_{i=1}^5z_i=j$.
Since the number of edges in a complete
$p$-partite graph with part sizes $c_1,\ldots,c_p$
is $\frac12(n^2-\sum_{i=1}^pc_i^2)$,
to decrease the number of edges by $d$, we require
\[
\begin{aligned}
2d
&=\sum_{i=1}^5(q_0+z_i)^2
-\bigl((5-j)q_0^2+j(q_0+1)^2\bigr)\\
&=\sum_{i=1}^5z_i^2-j.
\end{aligned}
\]
Thus it suffices to find integers $z_1,\ldots,z_5$
satisfying
\[
\sum_{i=1}^5z_i=j,\qquad
\sum_{i=1}^5z_i^2=j+2d.
\]
By Lemma~\ref{lem:five}, such integers exist.
Moreover, $|z_i|\leq\sqrt{j+2d}=O_p(\sqrt n)$.
Since $q_0=\Omega_p(n)$, all the new part sizes
are positive for sufficiently large $n$. The resulting complete $p$-partite graph $G$
has $n$ vertices and $e(G)=t_p(n)-d=m$.
By \eqref{eq:near-turan-sat}, we have
$s_{p+1}(G)=\Phi_p(\lambda)n^2+O_p(n)$.
Since $G$ is a blow-up of $B_p$ with all $U_i$
empty, no edge deletion is needed. This completes the proof.
\end{proof}

\section{Saturation for tree extensions of cliques}
\label{sec:transfer}

In this section, we establish a general transfer inequality
for graphs obtained by attaching trees and then apply it
to prove Theorem~\ref{thm:attachment}.

\subsection{A general transfer inequality}

\begin{lemma}\label{lem:isolates}
Let $J$ be a fixed graph and let $Q$ be a nonempty
$J$-free graph with $\delta(Q)\geq |V(J)|$.
If $Q^+$ is obtained from $Q$ by adding isolated vertices,
then $Q^+$ is $J$-free and
\[
\mathcal S_J(Q^+)=\mathcal S_J(Q).
\]
\end{lemma}

\begin{proof}
Put $h\coloneqq |V(J)|$. Since $\delta(Q)\geq h$, we have
$|V(Q)|\geq h+1$.
It is easy to see that adding isolated vertices to $Q$ cannot create a copy
of $J$, as all nonisolated vertices of such a copy
must lie in $Q$ and its isolated vertices can be
reassigned to unused vertices of $Q$.
Hence $Q^+$ is $J$-free.
The same argument shows that a non-edge $xy$ of $Q$
is $J$-saturating in $Q^+$ if and only if it is
$J$-saturating in $Q$.
It remains to show that no non-edge $xy$ of $Q^+$
with at least one endpoint outside $V(Q)$ is
$J$-saturating. 

Suppose that $xy$ is such a non-edge and that
$Q^++xy$ contains a copy $F$ of $J$.
Since $Q^+$ is $J$-free, we have $xy\in E(F)$.
If exactly one endpoint lies outside $Q$, say
$x\notin V(Q)$ and $y\in V(Q)$, then $x$ is a leaf
of $F$ with unique neighbor $y$.
Since $d_Q(y)\geq h$ and $|V(F)\cap V(Q)|\leq h-1$,
we can replace $x$ by a neighbor of $y$ in
$V(Q)\setminus V(F)$. If both endpoints lie outside $Q$, then $xy$
forms a component of $F$ isomorphic to $K_2$.
Since $|V(F)\cap V(Q)|\leq h-2$ and $\delta(Q)\geq h$,
we can choose two adjacent vertices
$u,v\in V(Q)\setminus V(F)$.
Replace $x$ and $y$ by $u$ and $v$, respectively. In either case, all nonisolated vertices of $J$
are now embedded in $Q$.
Since $|V(Q)|\geq h+1$, the isolated vertices of $J$
can be reassigned to unused vertices of $Q$,
giving a copy of $J$ in $Q$, a contradiction.
Thus $\mathcal S_J(Q^+)=\mathcal S_J(Q)$.
\end{proof}

\begin{theorem}\label{thm:general-transfer}
Fix an integer $r\geq2$ and a graph $F$. Let $H$ be
obtained by attaching trees to $F$ and taking the
disjoint union with a fixed $r$-colorable graph $B$,
possibly empty.
There exists a positive integer $C=C(H)$ such that,
for all sufficiently large $n$ and every integer
$s\geq1$,
\[
\min_{0\leq j\leq C}
f_F(n-j,t_r(n-j)+s)
\leq f_H(n,t_r(n)+s)
\leq f_F(n,t_r(n)+s).
\]
\end{theorem}

\begin{proof}
As $F\subseteq H$, every $F$-free graph $G$ is
$H$-free and $\mathcal S_H(G)\subseteq\mathcal S_F(G)$.
This gives the upper bound.

For the lower bound, let $G$ be an $H$-free graph
on $n$ vertices with $t_r(n)+s$ edges, and put
$h\coloneqq |V(H)|$.
Repeatedly delete a vertex whose degree in the
current graph is less than $h$.
Let $Q$ be the resulting induced subgraph after
$k$ deletions. Then
\begin{equation}\label{eq:transfer-pruning}
e(Q)\geq t_r(n)+s-hk.
\end{equation}
Since $r\geq2$ and $k\leq n$, we have
$e(Q)\geq t_r(n)-hn
\geq\lfloor n^2/4\rfloor-hn>0$
for sufficiently large $n$.
Thus $Q$ is nonempty and $\delta(Q)\geq h$.

We first show that every copy of $F$ in $Q$
can be extended to a copy of $H$ in $Q$.
The same holds in $Q+xy$ for any non-edge $xy$ of $Q$. Starting with a copy of $F$ in either $Q$ or $Q+xy$,
embed the vertices of the attached trees one at a time,
always choosing a vertex whose parent has already
been embedded.
Since each parent has at least $h$ neighbors in $Q$
and fewer than $h$ vertices have been used,
there is always an unused neighbor for the next vertex.

Let $X$ be the set of vertices used in embedding
$F$ and the attached trees.
Since $|X|\leq h$, deleting $X$ from $Q$ removes
at most $hn$ edges. By \eqref{eq:transfer-pruning},
we have
\begin{equation}\label{eq:transfer-dense}
\begin{aligned}
e(Q-X)
&\geq t_r(n)+s-hk-hn\\
&\geq t_r(n)-2hn\\
&=\frac{r-1}{2r}n^2-O_{r,H}(n).
\end{aligned}
\end{equation}
Since $e(Q-X)\leq\binom{|V(Q-X)|}{2}$,
we have $|V(Q-X)|=\Omega(n)$.
If $B$ is edgeless, its vertices can be embedded
directly into $Q-X$ for sufficiently large $n$.
Otherwise, $2\leq\chi(B)\leq r$, and the
Erd\H{o}s--Stone theorem \cite{ES} gives
\[
\begin{aligned}
\ex(|V(Q-X)|,B)
&=\frac{\chi(B)-2}{2(\chi(B)-1)}
|V(Q-X)|^2+o(n^2)\\
&\leq\frac{r-2}{2(r-1)}n^2+o(n^2).
\end{aligned}
\]
Since $\frac{r-1}{2r}>\frac{r-2}{2(r-1)}$,
\eqref{eq:transfer-dense} implies that
$e(Q-X)>\ex(|V(Q-X)|,B)$ for sufficiently large $n$.
Thus $Q-X$ contains a copy of $B$, completing
the embedding of $H$.

Since $G$ is $H$-free, the above argument shows
that $Q$ is $F$-free.
For any $xy\in\mathcal S_F(Q)$, the graph $Q+xy$
contains a copy of $H$.
As $Q$ is an induced subgraph of $G$, we have
$xy\in\mathcal S_H(G)$. Therefore,
\begin{equation}\label{eq:transfer-inclusion}
\mathcal S_F(Q)\subseteq\mathcal S_H(G),
\qquad
s_F(Q)\leq s_H(G).
\end{equation}

Set $C\coloneqq 4h+1$.
To bound $s_F(Q)$ in terms of $f_F$, we seek
an integer $N\in[n-C,n]$ such that
$|V(Q)|\leq N$ and $e(Q)\geq t_r(N)+s$.
Let $j\coloneqq\min\{k,C\}$ and $N\coloneqq n-j$.
Then $n-C\leq N\leq n$ and $|V(Q)|\leq N$.
Since $r\geq2$, for $n-C+1\leq\ell\leq n$
and sufficiently large $n$, we have
\[
\begin{aligned}
t_r(\ell)-t_r(\ell-1)
=\ell-\left\lceil\frac{\ell}{r}\right\rceil\geq\frac{\ell}{2}-1
\geq\frac{n}{3}.
\end{aligned}
\]
Summing over $N+1\leq\ell\leq n$ yields
\[
t_r(n)-t_r(N)
\geq\frac{jn}{3}
=\min\left\{\frac{kn}{3},\frac{Cn}{3}\right\}
\geq hk,
\]
where the last inequality follows from $k\leq n$,
$C\geq3h$, and $n\geq3h$.
Together with \eqref{eq:transfer-pruning}, this gives
\begin{equation}\label{eq:transfer-edge}
e(Q)\geq t_r(n)+s-hk\geq t_r(N)+s.
\end{equation}

Add isolated vertices to $Q$ to obtain a graph
$Q^+$ on $N$ vertices.
By Lemma~\ref{lem:isolates}, $Q^+$ is $F$-free and
$s_F(Q^+)=s_F(Q)$.
By \eqref{eq:transfer-edge}, we can delete edges
from $Q^+$ to obtain an $F$-free graph $L$ with
exactly $t_r(N)+s$ edges.
By monotonicity under edge deletion and
\eqref{eq:transfer-inclusion}, we have
\[
\begin{aligned}
s_H(G)
&\geq s_F(Q)=s_F(Q^+)\geq s_F(L)\geq f_F(N,t_r(N)+s)\\
&\geq\min_{0\leq i\leq C}
f_F(n-i,t_r(n-i)+s).
\end{aligned}
\]
Taking the minimum over all such graphs $G$
gives the desired lower bound.
\end{proof}

\subsection{Proof of Theorem~\ref{thm:attachment}}

To apply Theorem~\ref{thm:general-transfer} to cliques,
we use the following lemma, which controls the change
in the saturation parameter when the order of the
graph is increased by one.

\begin{lemma}\label{lem:duplicate}
Let $p\geq3$, $r\coloneqq p-1$, and let $N\geq r$ and
$s\geq1$ be integers. Then
\[
f_{p+1}(N+1,t_r(N+1)+s)
\leq f_{p+1}(N,t_r(N)+s)+N.
\]
\end{lemma}

\begin{proof}
If $f_{p+1}(N,t_r(N)+s)=+\infty$, the assertion
is immediate.
Otherwise, let $L$ be an extremal $K_{p+1}$-free
graph on $N$ vertices with $t_r(N)+s$ edges.
Recall that each part of $T_r(N)$ has size
$\lfloor N/r\rfloor$ or $\lfloor N/r\rfloor+1$.
Since $T_r(N+1)$ is obtained from $T_r(N)$ by
adding a vertex to a smallest part, we have
$d\coloneqq t_r(N+1)-t_r(N)=N-\lfloor N/r\rfloor$.
Thus every vertex of $T_r(N)$ has degree $d$ or $d-1$,
and every vertex in a smallest part has degree $d$.
Since $e(L)\geq t_r(N)$, we have
$2e(L)/N\geq 2t_r(N)/N>d-1$.
Thus $L$ contains a vertex $v$ with $d_L(v)\geq d$.

Let $L'$ be obtained from $L$ by adding a new vertex
$v'$ with $N_{L'}(v')=N_L(v)$.
The vertices $v$ and $v'$ are nonadjacent, and any
clique containing $v'$ can be transformed into a
clique in $L$ by replacing $v'$ with $v$.
Thus $L'$ is $K_{p+1}$-free and
\[
e(L')=e(L)+d_L(v)\geq t_r(N+1)+s.
\]

Let $xy$ be a non-edge of $L$ that is saturating
in $L'$, and let $K$ be a copy of $K_{p+1}$ in
$L'+xy$. The copy $K$ must contain the edge $xy$.
If $v'\notin V(K)$, then $K$ is contained in $L+xy$.
Otherwise, $v\notin V(K)$, as $vv'$ is a non-edge.
Replacing $v'$ with $v$ gives a copy of $K_{p+1}$
in $L+xy$.
Thus every saturating non-edge of $L'$ with both
endpoints in $V(L)$ is also saturating in $L$.
There are at most $N$ non-edges incident with $v'$,
so
\(s_{p+1}(L')\leq s_{p+1}(L)+N.\) 
By deleting surplus edges from $L'$ and applying
monotonicity under edge deletion, we obtain
\[
f_{p+1}(N+1,t_r(N+1)+s)
\leq s_{p+1}(L')
\leq f_{p+1}(N,t_r(N)+s)+N,
\]
as required.
\end{proof}

\begin{proof}[Proof of Theorem~\ref{thm:attachment}]
Set $r\coloneqq p-1$ and $s\coloneqq m-t_r(n)$, and let $C=C(H)$
be the constant in Theorem~\ref{thm:general-transfer}.
For every integer $0\leq j\leq C$, successive
applications of Lemma~\ref{lem:duplicate} give
$f_{p+1}(n,m)\leq
f_{p+1}(n-j,t_r(n-j)+s)+jn$.
Since $j\leq C$, by Theorem~\ref{thm:general-transfer},
we have
\[
\begin{aligned}
f_{p+1}(n,m)-Cn
&\leq\min_{0\leq j\leq C}
f_{p+1}(n-j,t_r(n-j)+s)\\
&\leq f_H(n,m)\\
&\leq f_{p+1}(n,m).
\end{aligned}
\]
Thus $0\leq f_{p+1}(n,m)-f_H(n,m)\leq Cn$,
as required.
\end{proof}

Combining Theorem~\ref{thm:attachment} with
\eqref{eq:profile}, we obtain the following corollary.

\begin{cor}\label{cor:poly}
Under the hypotheses of Theorem~\ref{thm:attachment},
uniformly for $t_{p-1}(n)<m\leq t_p(n)$, we have
\[
f_H(n,m)=
\Phi_p\!\left(
\frac{m-t_{p-1}(n)}{t_p(n)-t_{p-1}(n)}
\right)n^2+O_H(n).
\]
In particular, for every integer
$1\leq s\leq t_p(n)-t_{p-1}(n)$,
\[
f_H(n,t_{p-1}(n)+s)
=\frac{2(p-2)^2}{p(4p^2-11p+8)}n^2
+O_H(n+s).
\]
\end{cor}

\begin{proof}
The first assertion follows from
Theorem~\ref{thm:attachment} and \eqref{eq:profile}.
Set $\lambda\coloneqq s/(t_p(n)-t_{p-1}(n))$.
Since $t_p(n)-t_{p-1}(n)=\Theta_p(n^2)$,
by \eqref{eq:lipschitz}, we have
\(n^2|\Phi_p(\lambda)-\Phi_p(0)|
=O_p(n^2\lambda)=O_p(s).\) Thus, by the first assertion and
\eqref{eq:profile-endpoints},
\[
f_H(n,t_{p-1}(n)+s)
=\frac{2(p-2)^2}{p(4p^2-11p+8)}n^2
+O_H(n+s),
\]
as required.
\end{proof}

\section{Further questions}\label{sec:questions}

Theorem~\ref{thm:endpoint} determines the exact values
and extremal graphs for $0\leq d\leq\lfloor n/p\rfloor$.
A natural problem is to extend this characterization
to larger edge deficits, particularly to the range
$d=O(n)$.

In connection with Theorem~\ref{thm:deletions}, it
remains to determine whether exact extremizers can
always be obtained from blow-ups of $B_p$ by deleting
$O(n)$ edges, as asked in~\cite{HMMY}.

Theorem~\ref{thm:attachment} raises the more general
problem of characterizing the graphs $H$ containing
$K_{p+1}$ for which
$f_{p+1}(n,m)-f_H(n,m)=O_H(n)$ holds uniformly over
the Tur\'an range. A necessary condition is that $H$
has an edge $e$ with $\chi(H-e)=p$.
Otherwise, no non-edge of $T_p(n)$ is $H$-saturating,
so $f_H(n,t_p(n))=0$, whereas
$f_{p+1}(n,t_p(n))=n^2/(2p)+O_p(n)$.

\section*{Acknowledgments}

The author used ChatGPT (OpenAI) to assist in
manuscript editing and proof checking.
The author reviewed all AI-assisted content.

\end{document}